\documentclass{amsart}

\title[The linear order principle and the axiom of linear order]%
      {The linear order principle\\and the axiom of linear order}

\author[ChatGPT]{ChatGPT}

\author[Ju]{Daheng Ju}
 \address[Daheng Ju]
         {Department of Philosophy and Religious Studies, Peking University, 5 Yiheyuan Road, Beijing, 100871 China}
 \email{judaheng@pku.edu.cn}

\usepackage{amsmath,amsfonts,amssymb}
\usepackage{enumitem}
\usepackage{tikz}
\usetikzlibrary{arrows.meta}
\usepackage[hidelinks]{hyperref}
\hypersetup{
  pdftitle={The linear order principle and the axiom of linear order},
  pdfauthor={},
  pdfsubject={Weak forms of the axiom of choice},
  pdfkeywords={linear orders, ordering principle, Kinna-Wagner principles, Monro's models}
}

\newtheorem*{main}{Main Theorem}
\newtheorem{theorem}{Theorem}
\newtheorem{lemma}{Lemma}
\newtheorem{definition}{Definition}
\newtheorem{corollary}{Corollary}
\newtheorem{fact}{Fact}

\renewcommand{\emptyset}{\varnothing}
\newcommand{\ZF}{\mathsf{ZF}}
\newcommand{\ZFC}{\mathsf{ZFC}}
\newcommand{\AF}{\mathsf{AF}}
\newcommand{\LOP}{\mathsf{LOP}}
\newcommand{\OP}{\mathsf{OP}}
\newcommand{\ALO}{\mathsf{ALO}}
\newcommand{\KWP}{\mathsf{KWP}}
\newcommand{\V}{\mathbf{V}}
\newcommand{\LL}{\mathbf{L}}
\newcommand{\M}{\mathbf{M}}
\newcommand{\N}{\mathbf{N}}
\newcommand{\PP}{\mathbb{P}}
\newcommand{\Q}{\mathbb{Q}}
\newcommand{\Z}{\mathbb{Z}}
\newcommand{\Pow}{\mathcal{P}}
\newcommand{\Ord}{\mathrm{Ord}}
\newcommand{\seq}[1]{\langle #1\rangle}
\newcommand{\cat}{{}^{\frown}}
\newcommand{\ind}{\mathbf{1}}
\newcommand{\forces}{\Vdash}
\newcommand{\DOI}[1]{\href{https://doi.org/#1}{\textsc{doi}~\nolinkurl{#1}}}
\DeclareMathOperator{\Con}{Con}
\DeclareMathOperator{\trcl}{trcl}
\DeclareMathOperator{\Def}{Def}
\DeclareMathOperator{\Fn}{Fn}
\DeclareMathOperator{\dom}{dom}
\DeclareMathOperator{\Ev}{Ev}
\DeclareMathOperator{\Val}{Val}
\DeclareMathOperator{\tp}{tp}
\DeclareMathOperator{\lh}{lh}

\begin{document}

\begin{abstract}
By the axiom of linear order $(\mathsf{ALO})$ we mean that every set is equipotent to a set of mutually non-isomorphic linear orders. We prove in $\mathsf{ZF}$ minus the axiom of foundation that the linear order principle $(\mathsf{LOP})$ implies $\mathsf{ALO}$. We also show that if $\mathsf{ZF}$ is consistent, then so are $\mathsf{ZF}+\mathsf{ALO}+\neg\mathsf{LOP}$ and $\mathsf{ZF}+\neg\mathsf{ALO}$. The proofs were generated by ChatGPT.
\end{abstract}

\maketitle

\tableofcontents

\section{Introduction}\label{sec:introduction}

There are two ways of stating the well-ordering principle.
\begin{enumerate}[label=(\roman*)]
    \item Every set can be well-ordered.
    \item Every set is equipotent to a set of mutually non-isomorphic
    well-orders.
\end{enumerate}
Indeed, given a well-ordering $<$ of $X$, we assign to $x\in X$ the
well-ordering induced on $\{y\in X\mid y<x\}$. Distinct points give
non-isomorphic initial segments. Conversely, in (ii) we may replace
each well-order by the unique ordinal isomorphic to it. This gives a
bijection between $X$ and a set of ordinals.

What happens if we replace well-orders by linear orders in (i) and (ii)?

\begin{definition}\label{def:principles}
The \emph{linear order principle} $(\LOP)$, usually called the
\emph{ordering principle} $(\OP)$, asserts that every set can be linearly
ordered. By the \emph{axiom of linear order} $(\ALO)$ we mean that every
set is equipotent to a set of mutually non-isomorphic linear orders.
\end{definition}

Given a set $X$, we write $\ALO(X)$ if there exists a function
$x\mapsto L_x$ with domain $X$ such that each $L_x$ is a linear order
and, for every $x,y\in X$,
\[
              L_x\cong L_y\quad\Longleftrightarrow\quad x=y.
\]
Thus $\ALO$ asserts $\ALO(X)$ for every set $X$. We use strict linear
orders, including the empty order. In the definition we quantify over
actual orders, so there is no need to form their isomorphism classes.

We denote by $\ZF^-$ the theory obtained from $\ZF$ by deleting only the
axiom of foundation $\AF$. In particular, both power set and replacement
are retained.

\begin{main}\leavevmode
\begin{enumerate}[label=(\arabic*)]
    \item $\ZF^-+\LOP\vdash\ALO$.
    \item $\Con(\ZF)\ \Longrightarrow\ \Con(\ZF+\ALO+\neg\LOP)$.
    \item $\Con(\ZF)\ \Longrightarrow\ \Con(\ZF+\neg\ALO)$.
\end{enumerate}
\end{main}

We prove (1) in Section~\ref{sec:lop}. For (2), we show that the second
Kinna--Wagner principle implies $\ALO$ and use a partition of a set of
Cohen reals whose blocks cannot be linearly ordered as a family. For
(3), we use Monro's third model. Here it is important to obtain, in the
model itself, an isomorphism between two members of a given family of
linear orders indexed by the third level.

\section{From the linear order principle to the axiom of linear order}
\label{sec:lop}

In this and the next section we work in $\ZF^-$. We write
$[X]^{\leq\aleph_0}$ for the set of subsets of $X$ admitting an injection
into $\omega$.

\begin{theorem}\label{thm:local}
If $[X]^{\leq\aleph_0}$ can be linearly ordered, then $\ALO(X)$ holds.
\end{theorem}

The proof of (i) $\Rightarrow$ (ii) in the introduction breaks down
for linear orders. For example, a translation takes any open initial
segment of $(\Q,<)$ determined by a rational onto any other. This
very example suggests how to proceed.

Fix a linear ordering $\prec$ of $[X]^{\leq\aleph_0}$, and let
$a<b$ iff $\{a\}\prec\{b\}$. Suppose that $f$ is an automorphism of
$(X,<)$ and $x<f(x)$. Then the sets
\[
  \{f^{2i}(x)\mid i\in\Z\}\qquad\text{and}\qquad
  \{f^{2i+1}(x)\mid i\in\Z\}
\]
are disjoint and are interchanged by $f$. Thus $f$ cannot preserve the
ordering $\prec$ of these two sets. In the proof below we will have no
such $f$ at our disposal. It suffices, however, to construct a single
sequence on which a given isomorphism acts as a translation.

Let $\rho:\omega\to\Z$ be the enumeration $(0,1,-1,2,-2,\ldots)$.
For every $s\in X^\omega$ and $i=0,1$, let
\[
 U_i(s)=\{s(k)\mid k<\omega,\ \rho(k)\equiv i\pmod 2\}.
\]
Each member of $U_i(s)$ can be assigned its first occurrence among
the indicated coordinates. Thus $U_i(s)\in[X]^{\leq\aleph_0}$. Put
$b(s)=1$ if $U_0(s)\prec U_1(s)$, and $b(s)=0$ otherwise.

Let $T=X^{<\omega}\cup X^\omega$, ordered by proper initial segment.
For $x\in X$ let $T_x$ be $T$ with the following coloring, where
$\lh(s)$ denotes the length of $s$.
\begin{enumerate}[label=(\roman*)]
    \item If $\lh(s)=n<\omega$, the color of $s$ records $n$ and all
    the equalities and inequalities between the entries of
    $(x,s(0),\ldots,s(n-1))$.
    \item If $\lh(s)=\omega$, the color of $s$ records $\omega$ and
    $b(s)$.
\end{enumerate}
The finite comparison tables can be coded by natural numbers, leaving
two further numbers for the colors at level $\omega$. Isomorphisms of
colored trees and of colored linear orders are understood to preserve
colors.

\begin{lemma}\label{lem:shift}
For every $x,y\in X$, if $T_x\cong T_y$, then $x=y$.
\end{lemma}

\begin{proof}
Suppose that $\Theta:T_x\cong T_y$ and $x\neq y$. By taking the inverse
if necessary, we may assume that $x<y$. Note that if $s$ is finite and
$\Theta(s)=t$, then
\[
    x\longmapsto y,\qquad s(k)\longmapsto t(k)\quad(k<\lh(s))
\]
give a well-defined order-preserving partial map on $X$. Moreover,
extending $s$ extends this partial map.

Put $a_0=x$ and $a_1=y$. Then
$\Theta(\seq{a_0})=\seq{a_1}$, since the color of $\seq{a_0}$
records that its only entry is equal to $x$. We construct, by
induction on $n$, elements
\[
               a_{-n}<\cdots<a_0<a_1<\cdots<a_{n+1}
\]
such that, putting $s_n=\seq{a_{\rho(k)}\mid k\leq 2n}$, we have
\[
               \Theta(s_n)=\seq{a_{\rho(k)+1}\mid k\leq 2n}.
\]
We have just verified this for $n=0$. Given $s_n$, put
$u=s_n\cat\seq{a_{n+1}}$. Define $a_{n+2}$ and $a_{-n-1}$ successively by
\begin{align*}
     \Theta(u)&=\Theta(s_n)\cat\seq{a_{n+2}},\\
     \Theta^{-1}\bigl(\Theta(u)\cat\seq{a_{-n}}\bigr)
        &=u\cat\seq{a_{-n-1}}.
\end{align*}
Since $a_n$ is mapped to $a_{n+1}$, we have $a_{n+1}<a_{n+2}$.
Similarly, since $a_{-n}$ is mapped to $a_{-n+1}$, we have
$a_{-n-1}<a_{-n}$. This completes the induction. Both new entries are
uniquely determined, so no appeal to dependent choice has been made.

Let $s=\bigcup_{n<\omega}s_n$ and $t=\Theta(s)$. Since $t$ extends
every $\Theta(s_n)$, the two sequences are given by
\[
\begin{array}{c|rrrrrrrc}
  k       &0&1&2&3&4&5&6&\cdots\\
  \rho(k) &0&1&-1&2&-2&3&-3&\cdots\\ \hline
  s(k)    &a_0&a_1&a_{-1}&a_2&a_{-2}&a_3&a_{-3}&\cdots\\
  t(k)    &a_1&a_2&a_0&a_3&a_{-1}&a_4&a_{-2}&\cdots
\end{array}
\]
In other words, $s(k)=a_{\rho(k)}$ and $t(k)=a_{\rho(k)+1}$ for
every $k<\omega$. Consequently
\[
                U_0(t)=U_1(s),\qquad U_1(t)=U_0(s).
\]
The $a_i$'s are distinct, so the two sets are nonempty and disjoint.
Hence $b(t)=1-b(s)$, contradicting the preservation of colors.
\end{proof}

It remains to replace the colored trees by linear orders. We will use
the following observation twice. Let $\eta$ denote $(\Q,<)$, let $F_m$
be the $m$-element chain, and put
\[
                         J_m=\eta+F_m+\eta\qquad(m\geq 2).
\]

\begin{lemma}\label{lem:colors}
For a linear order $I$ colored by $c:I\to\omega$, put
$L(I,c)=\sum_{i\in I}J_{2+c(i)}$. Every isomorphism
$L(I,c)\cong L(I',c')$ induces an isomorphism $(I,c)\cong(I',c')$.
\end{lemma}

\begin{proof}
Call two points equivalent if the closed interval with these endpoints
is finite. This is a convex equivalence relation. In $L(I,c)$ its
non-singleton classes are just the copies of $F_{2+c(i)}$, since
$\eta$ is dense and has neither a first nor a last element. Ordered
as in $L(I,c)$, these classes give us a copy of $I$, and their
cardinalities give us the colors.
\end{proof}

\begin{proof}[Proof of Theorem~\ref{thm:local}]
Using disjoint copies, adjoin two new elements $\bot,\top$ to $X$,
one below and the other above all its elements. For each $s\in T$ put
\[
             s^-=s\cat\seq{\bot},\qquad s^+=s\cat\seq{\top}.
\]
Let $I$ be the set of all these sequences, ordered lexicographically.
No such sequence is a proper initial segment of another. In particular,
if $s$ is of length $\omega$, the last entry of $s^-$ or $s^+$ is at
position $\omega$.

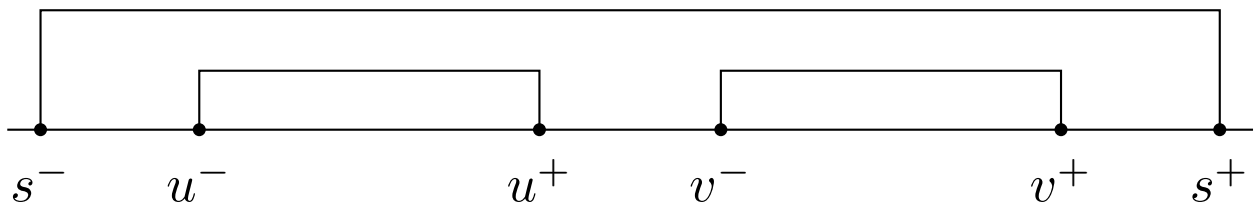
\begin{figure}[htbp]
\centering
\begin{tikzpicture}[x=1cm,y=1cm,thin]
  \draw (-.22,0)--(8.02,0);
  \draw (0,0)--(0,.79)--(7.8,.79)--(7.8,0);
  \draw (1.05,0)--(1.05,.39)--(3.3,.39)--(3.3,0);
  \draw (4.5,0)--(4.5,.39)--(6.75,.39)--(6.75,0);
  \foreach \x/\lab in {0/s^-,1.05/u^-,3.3/u^+,4.5/v^-,6.75/v^+,7.8/s^+}
     \fill (\x,0) circle (1.22pt) node[below=2pt] {$\lab$};
\end{tikzpicture}
\caption{Two incomparable extensions $u$ and $v$ of $s$.}
\label{fig:endpoints}
\end{figure}

If $u$ properly extends $s$, then $s^-<u^-<u^+<s^+$. If $u$ and $v$
are incomparable, the intervals corresponding to them are disjoint,
as in Figure~\ref{fig:endpoints}. Hence
\[
       s\text{ is a proper initial segment of }u
       \quad\Longleftrightarrow\quad s^-<u^-<s^+.
\]

For $x\in X$, color each $s^\pm$ by a natural number $c_x(s^\pm)$
recording the sign and the color of $s$ in $T_x$. In particular, the
length of $s$ can be read off from either color. If we restrict $I$ to
the endpoints belonging to nodes of any one length, $s^+$ is the
immediate successor of $s^-$ in this restriction. Thus any isomorphism
between $(I,c_x)$ and $(I,c_y)$ takes the two endpoints of a node to
the two endpoints of one and the same node. By the above equivalence,
it induces an isomorphism between $T_x$ and $T_y$.

Put $L_x=L(I,c_x)$. By Lemmas~\ref{lem:shift} and~\ref{lem:colors},
$L_x\cong L_y$ implies $x=y$. All sums were formed using disjoint
tagged copies of the summands, and the construction is uniform in $x$.
Replacement therefore gives the required function $x\mapsto L_x$.
\end{proof}

\begin{corollary}\label{cor:lop}
$\ZF^-+\LOP\vdash\ALO$.
\end{corollary}
\begin{proof}
Apply $\LOP$ to $[X]^{\leq\aleph_0}$ for each set $X$.
\end{proof}

\section{The second Kinna--Wagner principle}\label{sec:kwp}

In order to prove (2) of the Main Theorem, we give another sufficient
condition for $\ALO(X)$. Write $\Pow^2(\alpha)=\Pow(\Pow(\alpha))$.
Recall that the second Kinna--Wagner principle $\KWP_2$ asserts that
every set can be mapped one-to-one into $\Pow^2(\alpha)$ for some
ordinal $\alpha$.

\begin{theorem}\label{thm:kwp}
For every ordinal $\alpha$ there is a uniformly definable assignment
$A\mapsto K_A$ of linear orders to the members of $\Pow^2(\alpha)$ such
that $K_A\cong K_B$ iff $A=B$. In particular, $\ZF^-+\KWP_2\vdash\ALO$.
\end{theorem}

\begin{proof}
Fix an ordinal $\alpha$. For distinct $s,t\subseteq\alpha$ put
$s<_{\mathrm{lex}}t$ iff the least member of $s\mathbin{\triangle}t$
belongs to $t$. This is the lexicographic ordering of $\Pow(\alpha)$
obtained by identifying each subset of $\alpha$ with its characteristic
function.

For every $s\subseteq\alpha$ and $A\subseteq\Pow(\alpha)$, put
\[
   C_s=J_4+\sum_{\beta<\alpha}J_{2+\ind_s(\beta)}+J_5,\qquad
   K_A=\sum_{s\in(A,<_{\mathrm{lex}})} C_s,
\]
where $\ind_s$ is the characteristic function of $s$ and the $J_m$'s
are as in Lemma~\ref{lem:colors}. We claim that $K_A\cong K_B$ iff
$A=B$.

Consider only the non-singleton equivalence classes in the proof of
Lemma~\ref{lem:colors}. For example, if $\alpha=4$ and $s=\{0,3\}$,
the sizes of these classes in $C_s$, in their natural order, are
\[
                         4,\quad 3,\ 2,\ 2,\ 3,\quad 5.
\]
In general, given the four-element class of a summand $C_s$ in $K_A$,
the first five-element class to its right is the last non-singleton
class of the very same summand. Between the two there is a unique
increasing enumeration of the non-singleton classes by $\alpha$.
The $\beta$th class in this enumeration has three elements iff
$\beta\in s$.

Thus an isomorphism from $K_A$ onto $K_B$ takes the four-element class
corresponding to $s\in A$ to the four-element class corresponding to the
same $s$ in $B$. It follows that $A\subseteq B$. Applying the same
argument to the inverse, we get $A=B$. The converse is immediate.
This also covers $\alpha=0$ and the empty sum.

If $i:X\hookrightarrow\Pow^2(\alpha)$, then $x\mapsto K_{i(x)}$
witnesses $\ALO(X)$.
\end{proof}

\section{The models \texorpdfstring{$\LL(S)$}{L(S)}}\label{sec:models}

For the rest of the paper we take a ground model of $\ZFC+\V=\LL$.
Both models used below are of the form $\LL(S)$, where $S$ is a set
in a Cohen extension. We recall a few facts common to the two
constructions.

Let $\PP=\Fn(I,2,{<}\omega)$ be the set of finite partial functions
from $I$ to $2$, ordered by reverse inclusion. Two conditions are
compatible iff they agree on the intersection of their domains. If
$G$ is a generic filter, then $g=\bigcup G$ is a function from $I$
to $2$, since for each $i\in I$ the conditions having $i$ in their
domains are dense.

Suppose that $\V[G]\models\varphi(\dot x^G)$. Then there exists some
$p\in G$ such that $p\forces\varphi(\dot x)$. Moreover, for every
permutation $\pi$ of $I$ in the ground model,
\[
       p\forces\varphi(\dot x)
       \quad\Longleftrightarrow\quad
       \pi p\forces\varphi(\pi\dot x).
\]
Here and below $\dot x$ may stand for a finite tuple of names.
For assertions about $\LL(S)$ we apply these facts to the
relativization of $\varphi$ to $\LL(\dot S)$. In particular, if
$\pi\dot S=\dot S$, the relativizing class remains the same.
We recall the proofs in Appendix~\ref{app:forcing}. See also
\cite[Chapter~VII]{Kunen}.

In the extension, let $D_0=\trcl(\{S\})$ be the least transitive set
having $S$ as an element. Put
\[
 D_{\alpha+1}=\Def(D_\alpha),\qquad
 D_\lambda=\bigcup_{\alpha<\lambda}D_\alpha,\qquad
 \LL(S)=\bigcup_{\alpha\in\Ord}D_\alpha,
\]
where $\lambda$ is a nonzero limit ordinal and $\Def(D)$ is the set
of subsets of $D$ definable over $(D,\in)$ with parameters from $D$.
Then $\LL(S)$ is an inner model of $\ZF$, and the $D_\alpha$'s are
computed in the same way in $\LL(S)$ and in the extension
(Appendix~\ref{app:inner}).

It will be important that we can express by \emph{one} formula the
relation between an element of $\LL(S)$ and the parameters used to
define it.

\begin{lemma}\label{lem:ev}
In $\LL(S)$ there is a partial class function
\[
              (\xi,\bar z)\longmapsto\Ev_S(\xi,\bar z)
              \qquad(\xi\in\Ord,\ \bar z\in D_0^{<\omega}),
\]
uniformly definable from $S$, whose range is $\LL(S)$.
\end{lemma}

\begin{proof}
Take as basic terms ordinals, the constant $S$ and the projections
onto positions of $\bar z$. To form a new term, take an ordinal
$\alpha$, the G\"odel number of a formula $\varphi$ and a finite
list of terms, possibly empty. If their values form a tuple $\bar w$
of elements of $D_\alpha$, the value of the new term is
\[
          \{u\in D_\alpha\mid(D_\alpha,\in)\models\varphi(u,\bar w)\}.
\]
We leave the value undefined if the parameters or the arity are
incorrect. By induction on $\alpha$, every element of $D_\alpha$ is
the value of such a term for some $\bar z$. For the successor step
use the terms for the finitely many parameters in a definition,
concatenating their parameter tuples and adjusting the projections
accordingly.

A term can be coded by a finite sequence of ordinals. Well-order
these sequences first by their maximum, then by their length, and
finally lexicographically, putting the empty sequence first. Each
proper initial segment determined by a sequence is a set, so its
order type gives an ordinal code $\xi$ for the sequence. Evaluating
the term coded by $\xi$ requires only finite recursion and the
satisfaction relation for set structures. This gives the desired
$\Ev_S$.
\end{proof}

\section{A partition of a set of Cohen reals}\label{sec:partition}

Let $B$ be a partition of a set $R$ of reals, where by a real we mean
a subset of $\omega$. Since $B\subseteq\Pow^2(\omega)$,
Theorem~\ref{thm:kwp} gives us $\ALO(B)$. We would like to have a
model in which $B$ cannot be linearly ordered and $\ALO(X)$ holds for
\emph{every} set $X$. The latter requirement is easily met if we take
$\LL(B)$ as our model.

\begin{lemma}\label{lem:partition}
If $B$ is a partition of a set of reals, then
$\LL(B)\models\KWP_2$.
\end{lemma}

\begin{proof}
Work in $\LL(B)$. For $r\in R=\bigcup B$, denote by $B(r)$ the unique
member of $B$ containing $r$. Note that
\[
            \trcl(\{B\})\subseteq\{B\}\cup B\cup R\cup\omega.
\]
In any given representation as in Lemma~\ref{lem:ev}, we may pick a
real from each of the finitely many members of $B$ used as parameters.
We can then recover each such parameter from the corresponding real.
Allowing a leaf of a term to stand for $B(r)$ as well as for $r$, we
obtain a partial function $E(\xi,\bar r)$, definable from $B$, such
that every set in the model is a value of $E$ for some ordinal $\xi$
and some $\bar r\in R^{<\omega}$.

Given a set $X$, for each $x\in X$ let $\xi_x$ be the least ordinal
$\xi$ such that
$E(\xi,\bar r)=x$ for some $\bar r\in R^{<\omega}$, and put
\[
                   \gamma=\sup\{\xi_x+1\mid x\in X\}.
\]
We have an injection $j:\gamma\times R^{<\omega}\longrightarrow
\Pow(\gamma+\omega)$. Indeed, fix a pairing function
$\seq{\cdot,\cdot}_\omega$ on $\omega$. For $\bar r=(r_0,\ldots,r_{m-1})$
put
\begin{align*}
 d(\bar r)&=\{2m\}\cup
       \{2\seq{i,k}_\omega+1\mid i<m,\ k\in r_i\},\\
 j(\xi,\bar r)&=\{\xi\}\cup\{\gamma+n\mid n\in d(\bar r)\}.
\end{align*}
The unique even number in $d(\bar r)$ gives the length of $\bar r$,
and the unique member of $j(\xi,\bar r)$ below $\gamma$ gives $\xi$.

Finally, for every $x\in X$ let
\[
 i(x)=\{j(\xi,\bar r)\mid \xi<\gamma,\ \bar r\in R^{<\omega},\
                                  E(\xi,\bar r)=x\}.
\]
The $i(x)$'s are nonempty and pairwise disjoint. Thus $i$ maps $X$
one-to-one into $\Pow^2(\gamma+\omega)$. In taking the whole inverse
image of each $x$, we have avoided choosing a tuple of reals for
each member of $X$.
\end{proof}

We now use a variant of Monro's generic partition construction
\cite{Monro83}. Force with $\Fn(\omega\times\omega\times\omega,2,{<}\omega)$
and put
\begin{align*}
 r_{ij}&=\{k<\omega\mid g(i,j,k)=1\},&
 B_i&=\{r_{ij}\mid j<\omega\},\\
 B&=\{B_i\mid i<\omega\},&
 \N&=\LL(B).
\end{align*}
The reals at distinct positions are distinct, since at any two given
positions we can prescribe different values at a fresh $k$. Thus $B$
is an infinite partition of a set of reals. The indices $i,j$ are
available in the full extension. We do not assume that the enumeration
of the rows or the enumeration of a row belongs to $\N$.

\begin{theorem}\label{thm:partition}
$\N\models\ZF+\ALO+\neg\LOP$.
\end{theorem}

\begin{proof}
By Theorem~\ref{thm:kwp} and Lemma~\ref{lem:partition}, it suffices
to show that $B$ cannot be linearly ordered in $\N$.

Suppose that $B$ admits a linear ordering $<^*$ in $\N$. By the proof
of Lemma~\ref{lem:partition}, $<^*$ is the value of some $E(\xi,\bar r)$. Take distinct
$i,j$ such that neither $B_i$ nor $B_j$ contains an entry of $\bar r$.
We may assume that $B_i<^*B_j$. Take $p\in G$ forcing that, in
$\LL(\dot B)$, the term with code $\check\xi$ and parameters
$\dot{\bar r}$ gives a strict linear ordering of $\dot B$ in which
$\dot B_i$ precedes $\dot B_j$. We use the names
\begin{align*}
 \dot r_{ij}&=\{(\check k,p)\mid p\in\PP,\ p(i,j,k)=1\},\\
 \dot B_i&=\{(\dot r_{ij},\emptyset)\mid j<\omega\},\qquad
 \dot B=\{(\dot B_i,\emptyset)\mid i<\omega\},
\end{align*}
where $\emptyset$ is the weakest condition.

Let $H_i,H_j$ be the finite sets of columns used by $p$ in rows $i,j$,
respectively. Take a permutation $\sigma$ of $\omega$ with finite support
such that $\sigma[H_i]\cap H_j=\emptyset$. Let $\pi$ interchange the rows by
\[
                 (i,n,k)\longleftrightarrow(j,\sigma(n),k)
                 \qquad(n,k<\omega),
\]
fixing all other rows. Then $\pi$ fixes $\dot B$, $\check\xi$ and
$\dot{\bar r}$, and interchanges $\dot B_i$ and $\dot B_j$. Moreover,
$p$ and $\pi p$ have disjoint domains in the two rows and agree
elsewhere. Their union therefore forces that the very same strict linear
ordering puts each of $\dot B_i$ and $\dot B_j$ before the other, a
contradiction.
\end{proof}

Notice that the assignment $b\mapsto K_b$ of Theorem~\ref{thm:kwp},
for $b\in B$ and $\alpha=\omega$, already witnesses $\ALO(B)$ in
$\N$. It makes no reference to the enumeration of $B$.

\section{Monro's third model}\label{sec:monro}

We turn to (3) of the Main Theorem. Following \cite[Section~7]{Shani}, we realize
the three levels of Monro's third model \cite{Monro73} in a single
Cohen extension.

Force with $\Fn(\{1,2,3\}\times\omega\times\omega,2,{<}\omega)$ and
write $g_\ell(i,j)=g(\ell,i,j)$. Let $a^0_j=j$ and $A_0=\omega$.
For $\ell=1,2,3$ put
\[
 a^\ell_i=\{a^{\ell-1}_j\mid g_\ell(i,j)=1\},\qquad
 A_\ell=\{a^\ell_i\mid i<\omega\}.
\]
Let $\M=\LL(A_3)$.

By density, in each matrix any two distinct rows differ at some column,
every row contains infinitely many $1$'s and every column contains a
$1$. It follows by induction that the $a^\ell_i$'s at each level are
distinct and $\bigcup A_\ell=A_{\ell-1}$. Thus all three levels belong
to $\M$.

Since the elements of $A_1$ are infinite subsets of $\omega$, those
of $A_1,A_2,A_3$ have ranks $\omega,\omega+1,\omega+2$, respectively.
Among these elements membership can only hold between successive levels.

To compare this presentation with \cite[Definition~4.1]{Shani}, work
in the extension by the first $\ell-1$ matrices. Reindex both coordinates
of $g_\ell$ by the bijection $i\mapsto a^{\ell-1}_i$ of $\omega$ onto
$A_{\ell-1}$. By the product decomposition, the resulting matrix is
$\Fn(A_{\ell-1}\times A_{\ell-1},2,{<}\omega)$-generic over this
extension, hence over $\LL(A_{\ell-1})$. Its rows give precisely $A_\ell$.

By the \emph{type} of a finite tuple $\bar u$ of elements of
$A_1\cup A_2\cup A_3$ we mean the levels of its entries and the truth
values of $u_i=u_j$ and $u_i\in u_j$ for all pairs of positions $i,j$.
Write $\tp(\bar u/\bar a)$ for the type of the concatenation
$(\bar a,\bar u)$. We identify a type with its natural number code.
We will refer to elements of $A_1$ as lower parameters and to elements
of $A_2\cup A_3$ as upper parameters.

We give a direct proof of the special case of Shani's indiscernibility
lemma \cite[Lemma~7.2]{Shani} needed below.

\begin{lemma}\label{lem:indisc}
Let $\bar a$ be a finite tuple of lower parameters and let $\bar u,\bar v$
be finite tuples of upper parameters such that
$\tp(\bar u/\bar a)=\tp(\bar v/\bar a)$. Then for every formula
$\varphi$ and every finite tuple $\bar\xi$ of ordinals,
\[
 \M\models\varphi(A_3,\bar\xi,\bar a,\bar u)
 \quad\Longleftrightarrow\quad
 \M\models\varphi(A_3,\bar\xi,\bar a,\bar v).
\]
\end{lemma}

\begin{proof}
Suppose otherwise and take $p\in G$ forcing the first assertion and
the negation of the second, interchanging $\bar u$ and $\bar v$ if
necessary. Here the quantifiers of $\varphi$ are relativized to
$\LL(\dot A_3)$ and the elements of the three levels are given their
canonical names.

Let $\pi_0$ be the identity on $\omega$. Any three permutations
$\pi_1,\pi_2,\pi_3$ of $\omega$ in the ground model induce a permutation
$\pi$ of the forcing coordinates by
\[
        (\ell,i,j)\longmapsto
        (\ell,\pi_\ell(i),\pi_{\ell-1}(j)).
\]
Using $\dot a^0_j=\check j$ and
\[
       \dot a^\ell_i=\{(\dot a^{\ell-1}_j,p)\mid
                      p\in\PP,\ p(\ell,i,j)=1\},
\]
we get by induction that $\pi\dot a^\ell_i=\dot a^\ell_{\pi_\ell(i)}$
and $\pi\dot A_\ell=\dot A_\ell$.

Fixing $\bar a$ and sending $\bar u$ to $\bar v$ coordinatewise
prescribes a finite partial bijection at each positive level, since
the levels and equalities agree. At that level let $H$ consist of the
indices in the three tuples and those mentioned by $p$ as row or column
indices at this level. Send the remaining members of $H$ to distinct
indices outside $H$. Extend to a permutation $\pi_\ell$ of $\omega$
with finite support, so that $\pi_\ell$ belongs to the ground model.

We claim that $p$ and $\pi p$ are compatible. Suppose that a coordinate
of $p$ is sent to another coordinate of $p$. In the first matrix the
row index must be one of the indices of $\bar a$, and the column index
is fixed by $\pi_0$. In either of the other two matrices both indices
of the original coordinate must belong to the prescribed partial
bijections. Since $p\subseteq g$, the value there says precisely whether
the element indexed by the column belongs to that indexed by the row.
The types agree, so this value is the same at the image coordinate.
This proves the claim.

But $\pi p$ forces the first assertion with $\bar v$ in place of $\bar u$,
whereas $p$ forces its negation, a contradiction.
\end{proof}

Suppose that two tuples have the same type over some parameters. It
need not follow that we can interchange the tuples while preserving
the type of their concatenation. The following observation will allow
us to make two such interchanges.

\begin{lemma}\label{lem:third}
Fix finite tuples $\bar a$ of lower parameters and $\bar b$ of upper
parameters. Suppose that $\bar u$ and $\bar v$ are finite tuples of
upper parameters of the same type over $(\bar a,\bar b)$, each without
repetitions and disjoint from $\bar b$. Then there exists a tuple
$\bar w$ of this same type, disjoint from $\bar b,\bar u,\bar v$,
such that for $\bar e=\bar u,\bar v$ we have
\[
       \tp(\bar e,\bar w/\bar a,\bar b)
       =\tp(\bar w,\bar e/\bar a,\bar b).
\]
Here $\bar u$ and $\bar v$ may have entries in common.
\end{lemma}

\begin{proof}
Fix the indices of the old parameters and the common finite type.
Given any condition, take distinct fresh indices for $\bar w$ at the
appropriate levels, avoiding the old indices and all indices mentioned
by the condition at these levels. Prescribe the bits between $\bar w$
and $(\bar a,\bar b)$, as well as those within $\bar w$, according to
the given type. Next, put $0$ at every possible position between
$\bar w$ and either $\bar u$ or $\bar v$ in successive levels.

All the new bits involve fresh indices. The last requirement is
compatible with the preceding ones since $\bar u$ and $\bar v$ consist
of upper parameters outside $\bar b$. Any overlap of $\bar u$ and
$\bar v$ merely specifies a zero twice. The conditions realizing these
requirements for some fresh indices are therefore dense. By genericity
we obtain $\bar w$, which, being a finite tuple of elements of $\M$,
belongs to $\M$. There are no membership relations between $\bar w$
and either of the two old tuples, so both interchanges preserve type.
\end{proof}

\section{An isomorphism in Monro's third model}\label{sec:iso}

\begin{theorem}\label{thm:monro}
In $\M$, for every family $(L_q)_{q\in A_3}$ of linear orders there
exist distinct $s,t\in A_3$ such that $L_s\cong L_t$.
\end{theorem}

Fix in $\M$ a function $F$ with domain $A_3$ such that
$F(q)=L_q=(D_q,{<}_q)$ is a linear order for each $q\in A_3$.
By Lemma~\ref{lem:ev} we can write
\[
            F=\Ev_{A_3}(\xi_0,\bar a_0,\bar c,\bar r),
\]
where $\bar a_0,\bar c,\bar r$ are finite tuples without repetitions
from $A_1,A_2,A_3$, respectively. Indeed, apart from $A_3$ itself and
the natural numbers, every element of $\trcl(\{A_3\})$ belongs to one
of these three levels. In the notation for $\Ev$ we concatenate the
tuples following the ordinal argument. Whenever we apply
Lemma~\ref{lem:indisc} to a statement involving $F$, we understand
$F$ to be given by the above expression.

\begin{figure}[htbp]
\centering
\begin{tikzpicture}[x=1cm,y=1cm,>=Stealth,semithick]
  \node at (-.65,1.28) {$A_3$};
  \node at (-.65,0) {$A_2$};
  \node (s) at (2.1,1.28) {$s$};
  \node (t) at (5.8,1.28) {$t$};
  \node (c1) at (.5,0) {$c_1$};
  \node (d) at (2.1,0) {$d$};
  \node (c0) at (3.95,0) {$c_0$};
  \draw[->] (d)--(s);
  \draw[->] (c0)--(s);
  \draw[->] (c0)--(t);
\end{tikzpicture}
\caption{An example with $\bar c=(c_0,c_1)$. An arrow from $u$ to $v$
means $u\in v$. Here $c_0\in s\cap t$, $c_1\notin s\cup t$ and
$d\in s\setminus t$.}
\label{fig:upper}
\end{figure}
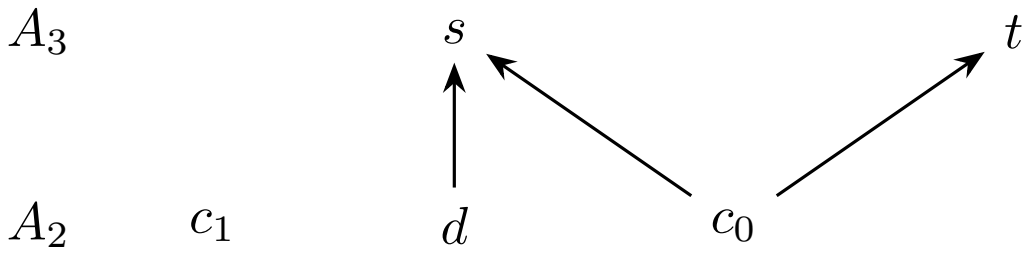

Suppose that $\bar c=(c_0,\ldots,c_{m-1})$. There are only finitely
many possibilities for $\{i<m\mid c_i\in q\}$ as $q$ runs through
$A_3$. Since $A_3$ is infinite, we can take distinct $s,t\in A_3$,
neither occurring in $\bar r$, such that
\[
                   c_i\in s\quad\Longleftrightarrow\quad c_i\in t
                   \qquad(i<m).
\]
Put $\bar b_q=(\bar c,\bar r,q)$ for $q=s,t$. Then
\begin{equation}\label{eq:base}
       \tp(\bar b_s/\bar a)=\tp(\bar b_t/\bar a)
       \qquad\text{for every }\bar a\in A_1^{<\omega}.
\end{equation}
The point of \eqref{eq:base} is that we may enlarge $\bar a$ as
often as we please. No member of $A_1$ can belong to either $s$ or
$t$, and the only possible membership relations with the entries of
$\bar c$ have already been taken into account. By extensionality there
is some $d\in A_2$ belonging to just one of $s$ and $t$. Such a $d$
cannot occur in $\bar c$ (Figure~\ref{fig:upper}). Thus
\eqref{eq:base} would fail if we allowed arbitrary parameters from $A_2$.

To represent an element of $D_s$ we may need upper parameters
outside $\bar b_s$. Which parameters should take their place when
we pass from $s$ to $t$? We will show that once the term and the
lower parameters have been fixed, the type of the extra upper
parameters suffices to determine the value in each order.

For $q=s,t$, consider codes of the form $e=(\xi,\bar a,\tau)$, where
$\xi$ is an ordinal, $\bar a$ is a finite tuple without repetitions
from $A_1$ extending $\bar a_0$, and $\tau$ is a finite type. Write
$\Val(q,e,z)$ if $z\in D_q$ and there exists a finite tuple $\bar u$ of
upper parameters, without repetitions and disjoint from $\bar b_q$,
such that
\begin{equation}\label{eq:val}
      \tp(\bar u/\bar a,\bar b_q)=\tau,\qquad
      \Ev_{A_3}(\xi,\bar a,\bar b_q,\bar u)=z.
\end{equation}
This defines a single first-order relation in $\M$, false for non-codes.

Every $z\in D_q$ has such a code. Indeed, take a term for $z$ as in
Lemma~\ref{lem:ev}. Append its new lower parameters to $\bar a_0$
and its new upper parameters to $\bar b_q$, listing each parameter
only once. Redirect the leaves of the term to the corresponding
positions. Take $\xi$ to be the code of the resulting term and $\tau$
to be the type of the new upper parameters over $(\bar a,\bar b_q)$.

\begin{lemma}\label{lem:unique}
For fixed $q$ and $e$ there exists at most one $z$ such that
$\Val(q,e,z)$.
\end{lemma}

\begin{proof}
Suppose that $\bar u$ and $\bar v$ give $z_{\bar u},z_{\bar v}\in D_q$
by \eqref{eq:val}. Take $\bar w$ as in Lemma~\ref{lem:third} with
$\bar b=\bar b_q$. By Lemma~\ref{lem:indisc}, the same term evaluated
at $\bar w$ also has a value $z_{\bar w}\in D_q$. Indeed, the assertion
that the term has a value in $D_q$ uses only $A_3$, ordinals and the
parameters displayed in \eqref{eq:val}.

Suppose that $z_{\bar u}<_q z_{\bar w}$. Express this as a comparison
between the values of the two terms with parameters $\bar u$ and
$\bar w$, respectively. Since
\[
    \tp(\bar u,\bar w/\bar a,\bar b_q)
       =\tp(\bar w,\bar u/\bar a,\bar b_q),
\]
Lemma~\ref{lem:indisc} gives $z_{\bar w}<_q z_{\bar u}$, a
contradiction. Similarly, $z_{\bar w}<_q z_{\bar u}$ is impossible.
By linearity, $z_{\bar u}=z_{\bar w}$. The same argument gives
$z_{\bar v}=z_{\bar w}$.
\end{proof}

Here we used linearity to conclude equality. The parameters defining
$<_q$ are all accounted for by $A_3,\xi_0,\bar a$ and $\bar b_q$.

If $\Val(q,e,z)$, write $v_q(e)=z$. By \eqref{eq:base} and
Lemma~\ref{lem:indisc}, $v_s(e)$ is defined iff $v_t(e)$ is defined.
Moreover, for any two codes $e_0,e_1$ for which these values are defined,
\begin{align}
  v_s(e_0)=v_s(e_1)&\quad\Longleftrightarrow\quad v_t(e_0)=v_t(e_1),
     \label{eq:equal}\\
  v_s(e_0)<_s v_s(e_1)&\quad\Longleftrightarrow\quad v_t(e_0)<_t v_t(e_1).
     \label{eq:order}
\end{align}
For \eqref{eq:equal}, apply Lemma~\ref{lem:indisc} to
$\exists z\,(\Val(q,e_0,z)\land\Val(q,e_1,z))$. Concatenate the lower
tuples of the two codes. Given this tuple and its splitting point, the
remaining data are ordinals. The extra upper parameters in
\eqref{eq:val} are bound variables, so \eqref{eq:base} applies.
For \eqref{eq:order}, use two values and compare them in $L_q$.

\begin{proof}[Proof of Theorem~\ref{thm:monro}]
By separation in $\M$, let
\[
 h=\{(z,w)\in D_s\times D_t\mid
             \exists e\,(\Val(s,e,z)\land\Val(t,e,w))\}.
\]
If $z\in D_s$, take a code $e$ for $z$. Then $v_t(e)$ is defined. By Lemma~\ref{lem:unique} and \eqref{eq:equal} this value is
independent of the code chosen. Thus $h$ is a function on $D_s$.
Interchanging $s$ and $t$ gives its inverse, and \eqref{eq:order}
shows that it preserves the order. Hence $h:L_s\cong L_t$.

Although we have placed no bound on the ordinal in $e$, the quantifier
$\exists e$ is an ordinary set quantifier. In particular, the above
definition gives an element of $\M$ itself.
\end{proof}

\begin{corollary}\label{cor:neg}
$\M\models\ZF+\neg\ALO$.
\end{corollary}
\begin{proof}
By Theorem~\ref{thm:monro}, $\ALO(A_3)$ fails in $\M$.
\end{proof}

\section{Summary}\label{sec:summary}

\begin{proof}[Proof of the Main Theorem]
Part (1) is precisely Corollary~\ref{cor:lop}. For (2) and (3), assume
that $\ZF$ is consistent. By G\"odel's theorem on the constructible
universe \cite[Chapter~VI]{Kunen}, so is $\ZFC+\V=\LL$. Both forcing
arguments can be formalized in this theory.

In the first construction, Theorem~\ref{thm:partition} shows that the
empty condition forces the relativization of each axiom of
$\ZF+\ALO+\neg\LOP$ to $\LL(\dot B)$. In the second,
Corollary~\ref{cor:neg} gives the same conclusion for $\ZF+\neg\ALO$
and $\LL(\dot A_3)$.

A proof of a contradiction in either theory would use only finitely
many of its axioms. Relativizing such a proof and applying the forcing
translation would yield a contradiction in $\ZFC+\V=\LL$. This proves
(2) and (3) without assuming that $\ZF$ has a transitive set model.
\end{proof}

We can now answer the question raised in the introduction. When we
replace well-orders by linear orders, (i) still implies (ii), even in
$\ZF^-$. The converse can fail in $\ZF$, as can (ii) itself. Assuming
the consistency of $\ZF$, the following table lists all possible
combinations of truth values for $\LOP$ and $\ALO$ in models of $\ZF$.
\[
 \begin{array}{lcc}
                  \text{Model}&\LOP&\ALO\\ \hline
    \text{Any model of }\ZFC   &\text{Yes}&\text{Yes}\\
    \N=\LL(B)                 &\text{No} &\text{Yes}\\
    \M=\LL(A_3)               &\text{No} &\text{No}
 \end{array}
\]

\appendix

\section{The truth lemma and permutations}\label{app:forcing}

For completeness we give the forcing arguments used in
Sections~\ref{sec:partition} and~\ref{sec:monro}. We follow the
convention that $q\leq p$ means that $q$ is stronger than $p$. A set of
conditions is dense below $p$ if every $q\leq p$ has an extension in
that set. For a name $\sigma$ let
\[
       \sigma^G=\{\nu^G\mid (\nu,r)\in\sigma
                                  \text{ for some }r\in G\}.
\]
As usual, $\check x$ denotes the canonical name for a ground model
set $x$.

We define the atomic forcing relation by simultaneous recursion on
the ranks of the names.
\begin{enumerate}[label=(\roman*)]
    \item $p\forces\sigma\in\tau$ iff the set of conditions $q$
    such that, for some $(\nu,r)\in\tau$, $q\leq r$ and
    $q\forces\sigma=\nu$, is dense below $p$.
    \item $p\forces\sigma\subseteq\tau$ iff for every $(\nu,r)\in\sigma$
    and every $q\leq p,r$, there exists some $t\leq q$ such that
    $t\forces\nu\in\tau$.
    \item $p\forces\sigma=\tau$ iff $p\forces\sigma\subseteq\tau$
    and $p\forces\tau\subseteq\sigma$.
\end{enumerate}
For a fixed pair of ranks, (i) and (ii) are defined before (iii).
In the recursive calls in (i) and (ii) one of the ranks decreases and
the other stays fixed, up to interchanging the arguments.

A conjunction is forced iff each conjunct is forced. We put
$p\forces\neg\varphi$ iff no $q\leq p$ forces $\varphi$, and
$p\forces\exists x\,\varphi(x)$ iff the set of $q$ such that
$q\forces\varphi(\nu)$ for some name $\nu$ is dense below $p$.
It follows immediately that forcing is preserved under strengthening.

\begin{fact}[Truth lemma]\label{fact:truth}
For every formula $\varphi$ and tuple of names $\bar\sigma$,
\[
       \V[G]\models\varphi(\bar\sigma^G)
       \quad\Longleftrightarrow\quad
       (\exists p\in G)\ p\forces\varphi(\bar\sigma).
\]
\end{fact}

\begin{proof}
For the atomic formulas we use the induction corresponding to the
above recursion. If $p\in G$ forces $\sigma\in\tau$, genericity gives
a $q\in G$ and a pair $(\nu,r)\in\tau$ as in (i). Then $r\in G$ and
$\sigma^G=\nu^G$ by induction. Conversely, if $\sigma^G\in\tau^G$,
take $(\nu,r)\in\tau$ such that $r\in G$ and $\sigma^G=\nu^G$.
By induction some member of $G$ forces $\sigma=\nu$. A common
strengthening in $G$ of this condition and $r$ forces $\sigma\in\tau$.

For inclusion, suppose that $p\in G$ forces $\sigma\subseteq\tau$.
Given $(\nu,r)\in\sigma$ with $r\in G$, take $q\in G$ below $p,r$.
By (ii) the conditions forcing $\nu\in\tau$ are dense below $q$.
Hence $\nu^G\in\tau^G$ by induction. For the converse, every condition
can be strengthened to one which either forces $\sigma\subseteq\tau$
or is below some $r$ with $(\nu,r)\in\sigma$ and has no extension
forcing $\nu\in\tau$. This follows by negating (ii). A condition of
the latter kind in $G$ would give a member $\nu^G$ of
$\sigma^G\setminus\tau^G$, by induction. This proves the assertion
for inclusion. Equality follows from (iii) and the directedness of $G$.

Now proceed by induction on formulas. For conjunction use directedness
again. For negation use the density of the conditions forcing either
$\varphi$ or $\neg\varphi$. For the existential quantifier, if $p\in G$
forces the existential statement, genericity gives some $q\in G$ and
a name witnessing it. Conversely, a witness in $\V[G]$ has a name, and
by induction some member of $G$ forces the formula for that name.
\end{proof}

\begin{fact}[Permutation lemma]\label{fact:symmetry}
Let $\pi$ be a permutation of $I$ in the ground model. Then
\[
          p\forces\varphi(\bar\sigma)
          \quad\Longleftrightarrow\quad
          \pi p\forces\varphi(\pi\bar\sigma).
\]
\end{fact}

\begin{proof}
Define $(\pi p)(\pi i)=p(i)$ for $i\in\dom(p)$, with domain
$\pi[\dom(p)]$, and put
\[
          \pi\sigma=\{(\pi\nu,\pi r)\mid(\nu,r)\in\sigma\}.
\]
In particular, $\pi\check x=\check x$. Since $\pi$ preserves the
ordering of conditions and density below a condition, each of
(i)--(iii) is preserved by the simultaneous action on conditions and
names. Induction on the ranks of the names, followed by induction on
formulas, gives the result.
\end{proof}

\section{The inner model generated by a set}\label{app:inner}

We verify the facts about $\LL(S)$ used in Section~\ref{sec:models}.
Here we work in the full forcing extension.

\begin{fact}
$\LL(S)$ is a transitive class model of $\ZF$ containing $S$ and all
ordinals. The hierarchy $(D_\alpha)_{\alpha\in\Ord}$ is absolute
between $\LL(S)$ and the full extension.
\end{fact}

\begin{proof}
The $D_\alpha$'s are transitive and increasing. Indeed, if $D$ is
transitive and $a\in D$, then $a=\{u\in D\mid u\in a\}$, so
$D\subseteq\Def(D)$, and every member of $\Def(D)$ is a subset of
$D$. Also, $D_\alpha\cap\Ord$ is an ordinal definable over $D_\alpha$
and hence belongs to $D_{\alpha+1}$. Thus the ordinal heights of the
levels increase strictly, and $\LL(S)$ contains all ordinals. The
recursion defining the levels gives a class definition of $\LL(S)$
with parameter $S$.

We first check reflection for any given finite list of formulas,
closed under subformulas. Start with an arbitrary level $D_{\alpha_0}$.
Given $\alpha_n$, consider each existential formula on the list and
each tuple of parameters from $D_{\alpha_n}$ for its free variables.
If there is a witness in $\LL(S)$, take the least stage containing
some such witness. By replacement in the full extension, there is an
$\alpha_{n+1}>\alpha_n$ exceeding all the stages so obtained. Take
the least such $\alpha_{n+1}$. Put $\lambda=\sup_{n<\omega}\alpha_n$.

Every finite tuple from $D_\lambda$ belongs coordinatewise to some
$D_{\alpha_n}$. For any existential formula on the list with these
parameters, if it holds in $\LL(S)$ then a witness already occurs in
$D_{\alpha_{n+1}}$. By induction on formulas, $D_\lambda$ and $\LL(S)$
agree on the given list for all parameters from $D_\lambda$.

Extensionality and foundation follow by transitivity, and infinity
follows from $\omega\in\LL(S)$. The empty set, pairs and unions are
definable over sufficiently large levels. For separation, take a
reflecting level containing the given set and all parameters. The
required subset is definable over this level and therefore belongs
to the next one. For replacement, reflect both the formula defining
the function and the formula asserting the existence of a value.
The reflecting level then contains all the values, and their range
is a definable subset of it.

For power set, let $a\in\LL(S)$. In the full extension form
$\Pow(a)\cap\LL(S)$ and bound the stages of first appearance of its
members by replacement. Take $D_\alpha$ containing $a$ and all these
members. Then
\[
           \Pow(a)\cap\LL(S)=\{u\in D_\alpha\mid u\subseteq a\}
                              \in D_{\alpha+1}.
\]
This verifies all the axioms of $\ZF$.

Finally, the transitive closure of $\{S\}$ and satisfaction for set
structures are absolute between the two models. Thus induction on
$\alpha$ shows that each $D_\alpha$ computed in $\LL(S)$ is the
original $D_\alpha$. In particular, the evaluation of the terms of
Lemma~\ref{lem:ev} can be carried out in $\LL(S)$.
\end{proof}

\bibliographystyle{amsalpha}
\bibliography{main}

\end{document}